\documentclass[12pt,a4paper]{article}

\usepackage{amssymb}
\usepackage{amsmath}
\usepackage{indentfirst}
\usepackage{t1enc}
\usepackage{array}
\usepackage{graphpap}
\usepackage[mathscr]{eucal}
\usepackage{enumerate}
\usepackage{tabularx}
\usepackage{graphicx}
\usepackage[colorlinks=true,linkcolor=blue,citecolor=blue,
  urlcolor=blue]{hyperref}
\usepackage[hyphenbreaks]{breakurl}
\usepackage{amsthm}
\usepackage[normalem]{ulem}

\usepackage{tikz} 
\usepackage{pgfplots} 
\usetikzlibrary{shapes,arrows}

\usepackage[latin2,utf8]{inputenc}

\begin{document}

\theoremstyle{plain}
\newtheorem{thm}{Theorem}
\newtheorem{cor}{Corollary}
\newtheorem{lem}{Lemma}
\newtheorem{dfn}{Definition}
\newtheorem{rmk}{Remark}
\newtheorem{cns}{Construction}
\newtheorem{exm}{Example}
\newtheorem{prs}{Proposition}
\newtheorem{prob}{Problem} 
\newtheorem{ntn}{Notation}
\newtheorem{conj}{Conjecture}
\newtheorem{prop}{Proposition}
\newtheorem{fel}{Exercise}
\newtheorem{thmalph}{Theorem}
\renewcommand{\thethmalph}{\Alph{thmalph}}

\newtheorem{theorem}{Theorem}
\newtheorem{definition}{Definition}

\newcommand{\gc}{\operatorname{gcd}}
\newcommand{\mc}{\mathcal}
\newcommand{\mr}{\mathscr}
\newcommand{\ab}[1]{\left\vert{#1}\right\vert}
\newcommand{\zj}[1]{\left({#1}\right)}
\newcommand{\norma}{N_{\mathbb F_{q^n}/\mathbb F_q}}
\newcommand{\normawp}{N_{\mathbb F_{p^n}/\mathbb F_p}}
\newcommand{\normfield}{\mc N_{\mathbb F_{q^n}/\mathbb F_q} (f)}

\renewcommand{\baselinestretch}{1.38}
\renewcommand\thefootnote{\relax}

\newcommand{\bs}{\bigskip}
\newcommand{\bi}{\bigskip\noindent}
\newcommand{\red}[1]{\textcolor{red}{#1}}
\newcommand{\blue}[1]{\textcolor{blue}{#1}}
\newcommand{\lb}[1]{\label{#1}}
\allowdisplaybreaks[1]

\normalsize

\sloppy

%\numberwithin{equation}{section}
%\setcounter{tocdepth}{1}

%Page 1
\title{A Generalization and Cryptographic Application of the Mason--Stothers Theorem}

\author{Katalin Gyarmati, Imre Z. Ruzsa}
\date{}

%\\
%\indent Research supported by the Hungarian National Research Development and 
%Innovation Fund KKP133819.}

%%\thanks{}
\maketitle

\begin{abstract}
  In this paper, we generalize the Mason--Stothers theorem (also known as the $abc$-theorem for polynomials) to vanishing sums of more than three terms. Unlike several previous generalizations, our main theorem is valid not only over the field of complex numbers ($F=\mathbb{C}$) but also over the algebraic closure of finite fields ($F=\overline{\mathbb{F}_p}$). From this, we derive an upper bound on the exponent $k$ in polynomial equations of the form
$$ \lambda_1 p_1^k + \lambda_2 p_2^k + \dots + \lambda_m p_m^k = c_1t+c_0.$$
Finally, relying on these algebraic results, we present an application to pseudorandom sequences. We construct a new, large family of pseudorandom binary sequences with a square-root-type upper bound on the cross-correlation measure $\Phi_\ell(\mathcal{F})$. While our quantitative approach focuses on combinatorial and statistical properties rather than operational cryptographic security, a small higher-order cross-correlation serves as a rigorous mathematical indicator of structural complexity and higher-order statistical independence.
\end{abstract}

\section{Introduction}

The study of vanishing polynomial sums over a field is an excellent starting point for exploring the function field analogues of difficult number-theoretic problems. The most well-known example is the polynomial analogue of the $abc$-conjecture, known as the Mason--Stothers theorem. This result reveals an important relationship between the degrees of polynomials in a vanishing sum and the number of their distinct zeros.

We define the number of distinct roots of a polynomial $f$ as follows:

\begin{dfn}
  Let $f$ be a non-zero polynomial in $F[t]$, where $F$ is a field. We denote by $r(f)$ the number of distinct roots of $f$ in an algebraic closure of $F$.
  In the case of multivariate polynomials, we define $r(f)$ as follows:
  Let $f$ be a non-zero (possibly multivariate) polynomial over $\mathbb{C}$ or
  $\overline{\mathbb F_p}$. Then we can factorize $f$ as
\begin{equation}
    f = f_1^{e_1} f_2^{e_2} \cdots f_s^{e_s}
\end{equation}
with all $f_i$ being irreducible and pairwise relatively prime polynomials, and all $e_i \ge 1$. Let
\begin{equation*}
    \textup{rad}(f) := f_1 f_2 \cdots f_s
\end{equation*}
be the square-free part of $f$, and denote by $r(f)$ the degree of $\textup{rad}(f)$.
\end{dfn}

The classical Mason--Stothers theorem~\cite{Masonfunction, Sto}
states the following:

\begin{thmalph}[Mason--Stothers]\lb{thm01}
  If $f_1, f_2, f_3 \in F[t]$ are non-zero polynomials, not all of which have zero derivatives, such that $\gcd(f_1,f_2,f_3)=1$ and $f_1 + f_2 + f_3 = 0$, then:
\[ \max_{1 \le i \le 3} \deg(f_i) \le r(f_1 f_2 f_3) - 1. \]
\end{thmalph}

Several generalizations of this theorem to sums of more than three terms have been established. Earlier significant results include the works of Voloch~\cite{Voloch} and Brownawell and Masser~\cite{BrownawellMasser}, who proved similar and more general $abc$ statements. A subsequent significant contribution was made by Vaserstein and Wheland~\cite[Theorem 2.2]{Vanishing},
who extended the scope of the theorem to more than three terms.

\begin{thmalph}[Vaserstein--Wheland, 2003]\lb{thm02}
Let $m \ge 2$, and let $f_j \in F[t]$ be non-zero polynomials for $j=0, \dots, m$, satisfying $f_1 + \dots + f_m = f_0$. Suppose that $\gcd(f_1, \dots, f_m) = 1$, $\textup{char}(F) = 0$, not all $f_j$ are constants, and no non-empty proper subsum of $f_1, \dots, f_m$ vanishes. Then:
\begin{itemize}
    \item[(a)] $\deg(f_0) < (m-1) \sum_{j=0}^{m} r(f_j)$,
    \item[(b)] $\deg(f_0) \le (r(f_0 f_1 \dots f_m) - 1) \frac{m(m-1)}{2}$.
\end{itemize}
\end{thmalph}

More recently, de Bondt~\cite[Theorem 1.3]{Bondt} proposed another generalization (currently available as an arXiv preprint), which also relaxes the pairwise coprimality condition by focusing on the behavior of subsums. His main result is formulated as follows:

\begin{thmalph}[de Bondt]\lb{thm03}
  Let $f_1, f_2, \dots, f_m$ be non-zero (possibly multivariate) polynomials over $\mathbb{C}$, not all constant, such that $f_1 + f_2 + \dots + f_m = 0$.
  Assume furthermore that for all $1\le i_1<i_2<\dots<i_s\le m$, if
  \[
    f_{i_1}+f_{i_2}+\dots+f_{i_s}=0,\ \
    \textup{ then }\ \gcd\left(f_{i_1},f_{i_2},\dots,f_{i_s}\right)=1. 
  \]  
Then for each $i \in \{1, 2, \dots, m\}$, we have:
\[ \deg(f_i) \le (m-2) \left( \sum_{j=1}^{m} r(f_j) - 1 \right). \]
\end{thmalph}

Related aspects of vanishing polynomial power sums have been explored by Gyarmati~\cite{GyarRami}.

The aim of the present paper is to generalize these results to positive characteristic in a form that is explicitly tailored for obtaining bounds on polynomial power sums, followed by a quantitative application to pseudorandom sequences. 
While over the field of complex numbers our Theorem~\ref{thm04} below is slightly weaker than the bounds provided by Vaserstein--Wheland (Theorem~\ref{thm02}), de Bondt (Theorem~\ref{thm03}), and related recent sum formulas (e.g., Granville~\cite{granville202X}), its primary algebraic novelty lies in successfully carrying over the explicit quantitative bound and the specific subsum condition to positive characteristic ($F=\overline{\mathbb{F}_p}$). 

We note that generalized $abc$-type theorems over finite fields have also been investigated by Jeong~\cite{Jeong}, utilizing Wronskians associated with hyperderivatives and Galois derivatives. However, Jeong's results strictly require the polynomials to be pairwise relatively prime. In contrast, inspired by de Bondt's approach, our Theorem~\ref{thm04} substantially relaxes this condition, requiring only that the elements of any vanishing linear combination be relatively prime. Furthermore, by restricting the degrees to $\deg(f_i) < p$, we maintain the exact structure of the classical Wronskian over $\mathbb{C}$. This yields a fully explicit bound depending purely on the number of distinct roots $r(f_j)$, free from the shift-parameters present in Jeong's higher-radical bounds. This precise algebraic formulation is essential for deriving our polynomial power sum corollaries.

The second author of this paper, Imre Ruzsa, heard the proof of the case of $\mathbb C$ from Béla Brindza, who unfortunately passed away in 2003 and had not published this result. The proof can be extended to positive characteristic as well, leading to the following result:

\begin{thm}\label{thm04}
  Let $F$ be either the field $\mathbb{C}$ or $\overline{\mathbb{F}_p}$.
  Let $m \ge 3$ be an integer, and let $f_1, f_2, \dots, f_m \in F[t]$ be non-zero polynomials, at most one of which is constant, such that $$f_1 + f_2 + \dots + f_m = 0.$$
Assume furthermore that for all $1\le i_{1}<i_{2}<\dots<i_{s}\le m$
and $\lambda_{1},\dots,\lambda_{s}\in F\setminus\{ 0\},$ if
\begin{equation}
  \lambda_{1}f_{i_{1}}+\lambda_{2}f_{i_{2}}+\dots+\lambda_{s}f_{i_{s}}=0,
  \quad \textup{then\ } \gcd(f_{i_{1}},f_{i_{2}},\dots,f_{i_{s}})=1.\lb{relp}
\end{equation}  
Additionally, assume that if \mbox{$F=\overline{\mathbb{F}_{p}}$}, then
\[
  \max\{\deg(f_1),\deg(f_2),\dots,\deg(f_m)\} < p.
\]
This degree condition is not required in the case $F=\mathbb{C}$.
Then for each $i\in\{1,2,\dots,m\}$, we have:
  \[ \deg(f_i) \le (m-2) \sum_{j=1}^{m} r(f_j) - \frac{(m-2)(m-1)}{2}. \]
\end{thm}

\noindent\textbf{Remark:} Wronskian methods for multi-term $abc$-type theorems in characteristic $p$ were studied by Wang~\cite{Wang} via Hasse derivatives, and related degree-bounding techniques were utilized by Shparlinski and Voloch~\cite{ShparlinskiVoloch} and Jeong~\cite{Jeong}.
The main novelty of Theorem~\ref{thm04} is that under the degree bound $\deg(f_i) < p$ and the relaxed subsum condition~\eqref{relp}, classical derivatives suffice to give a simple, explicit $m$-term bound over $\overline{\mathbb{F}_p}$, avoiding Hasse derivatives and subfield independence conditions. This clean formulation directly yields the power-sum bounds in Corollaries~\ref{cor01} and \ref{cor02}, which are essential for estimating the cross-correlation measure of our sequence families.

The following result follows easily from this theorem:

\begin{cor}\label{cor01} 
  Let $F$ be either the field $\mathbb{C}$ or $\overline{\mathbb{F}_p}$. Let $p_1, p_2, \dots, p_m$ be non-zero polynomials over $F$, not all constant,
  such that no polynomial is a constant multiple of another, and let
  $\lambda_1,\lambda_2,\dots,\lambda_m\in F\setminus\{0\}$ and $k \in \mathbb{Z}^+$ be such that
  \[
    \lambda_1p_1^k + \lambda_2p_2^k + \dots + \lambda_mp_m^k = 0.
  \]
  Furthermore, assume that if \mbox{$F = \overline{\mathbb{F}_p}$}, then
  $$\max \{ \deg(p_1), \deg(p_2), \dots, \deg(p_m) \} < p/k.$$
  Then
  \[
    k\le m(m-2)-1.
  \]
\end{cor}

The following corollary can be effectively applied to construct large families of sequences with strong pseudorandom properties. This will be discussed in more detail in the next section.

\begin{cor}\label{cor02}
  Let $F$ be either the field $\mathbb{C}$ or $\overline{\mathbb{F}_p}$.
  Let $p_1, p_2, \dots, p_m \in F[t]$ be polynomials of degree at least one, such that no polynomial is a constant multiple of another, and let
  $\lambda_1, \dots, \lambda_m \in F\setminus\{0\}$ and $k \in \mathbb{Z}^+$ be such that
  \[
   \lambda_1p_1^k + \lambda_2p_2^k + \dots + \lambda_mp_m^k 
  \]
  is a polynomial of degree at most one.
  Furthermore, assume that if \mbox{$F = \overline{\mathbb{F}_p}$}, then $\max \{ \deg(p_1), \deg(p_2), \dots, \deg(p_m) \} < p/k$. Then for $m=1$ we have $k=1$, while
  for $m\ge 2$ we have
  \[
    k \le m(m-1).
  \]
  Equality can only occur in the case $m=2$. Thus, for $m\ge 3$
  we have
  \[
    k\le m(m-1)-1.
  \]  
\end{cor} 

\bigskip
\noindent \textbf{Remark:} We briefly prove that Theorem~\ref{thm04} is sharp up to a factor of $2$ over $\mathbb{C}$. That is, for every positive integer $m \ge 3$, there exist polynomials $f_1, f_2, \dots, f_m \in \mathbb{C}[t]$ such that the conditions of Theorem~\ref{thm04} hold, but:

\begin{equation}\label{foegy}
2\max_{1 \le i \le m} \deg(f_i) \geq (m-2) \sum_{j=1}^m  r(f_j) - \frac{(m-2)(m-1)}{2}.
\end{equation}

Indeed, if $\varepsilon$ is a primitive $\ell$-th root of unity, then for $n \in \mathbb{N}$:
\[
\sum_{j=0}^{\ell-1} \varepsilon^{jn} = 
\begin{cases} 
\ell, & \text{if } \ell \mid n, \\ 
0, & \text{if } \ell \nmid n. 
\end{cases}
\]

First, let $m$ be odd: $m = 2\ell + 1$ ($\ell \ge 1$). Consider the following identity:
\[
\sum_{\varepsilon : \varepsilon^\ell = 1} (t + \varepsilon)^{\ell^2} - \ell \sum_{r=0}^{\ell} \binom{\ell^2}{r \ell} t^{r \ell} = 0.
\]
We note that a very similar example already occurs in Newman and Slater~\cite{NewmanSlater}, who attribute it to the unpublished Ph.D. thesis of Molluzzo.
Let $f_1, f_2, \dots, f_{2\ell+1}$ be the polynomials appearing in the above linear combination. 
To verify condition~\eqref{relp} for any vanishing linear combination, note that the monomials $1, t^\ell, t^{2\ell}, \dots, t^{\ell^2}$ have different degrees and are therefore linearly independent. Consequently, any non-trivial vanishing linear combination of a subcollection must include at least one polynomial of the form $(t+\varepsilon)^{\ell^2}$. The only root of this polynomial is $-\varepsilon$. Since the $\ell$-th roots of unity are distinct and non-zero, $-\varepsilon$ is not a root of any other polynomial in the entire collection (neither of $(t+\varepsilon')^{\ell^2}$ for $\varepsilon' \neq \varepsilon$, nor of $t^{r\ell}$). Thus, $(t+\varepsilon)^{\ell^2}$ is relatively prime to all other polynomials in the linear combination, meaning that the greatest common divisor of the polynomials in any valid vanishing linear combination is $1$. Hence, condition~\eqref{relp} is indeed satisfied. For these:
\[
\max_{1 \le i \le m} \deg(f_i) = \ell^2
\]
and
\begin{align*}
  (m-2) \sum_{j=1}^m  r(f_j) - \frac{(m-2)(m-1)}{2} &= (2\ell-1) \cdot 2\ell - \frac{(2\ell-1) \cdot 2\ell}{2}\\
  &= \ell(2\ell-1).
\end{align*}
Thus~\eqref{foegy} is indeed satisfied.
If $m$ is even, $m = 2\ell$ ($\ell \ge 2$), then consider the following identity:
\[
\sum_{\varepsilon : \varepsilon^\ell = 1} (t + \varepsilon)^{\ell^2-\ell} - \ell \sum_{r=0}^{\ell-1} \binom{\ell^2-\ell}{r \ell} t^{r \ell} = 0.
\]
Let $f_1, f_2, \dots, f_{2\ell}$ be the polynomials appearing in the above linear combination. In this case,~\eqref{relp} also holds. Furthermore, $\max_{1 \le i \le m} \deg(f_i) = \ell^2 - \ell$, and:
\begin{align*}
  (m-2) \sum_{j=1}^m  r(f_j) - \frac{(m-2)(m-1)}{2} &= (2\ell-2)(2\ell-1) - \frac{(2\ell-2)(2\ell-1)}{2}\\
  &= (\ell-1)(2\ell-1).
\end{align*}
Thus~\eqref{foegy} is indeed satisfied.

%%%%%%%%%%%%%%%%%%%%
% Kriprográfiai rész 
%%%%%%%%%%%%%%%%%%%

\section{Application to Pseudorandom Binary Sequence Families: The Significance of the Cross-Correlation Measure}

Pseudorandom binary sequences play a pivotal role in modern applications such as cryptography and Code Division Multiple Access (CDMA) systems. The pseudorandomness of a single sequence $E_N$ is traditionally characterized by measures such as the well-distribution measure $W(E_N)$ or the correlation measure $C_\ell(E_N)$ introduced by Mauduit and S\'ark\"ozy in \cite{MS1996}. These measures are defined as follows:

\begin{dfn}\label{dfn01}
For a binary sequence
\[
E_N=(e_1,\dots,e_N)\in\{-1,+1\}^N,
\]
define the \textit{well-distribution measure of} $E_N$ as
\[
W(E_N)=\max_{a,b,t} \left| \sum_{j=1}^{t}e_{a+jb} \right|,
\]
where the maximum is taken over all $a,b,t$ such that $a\in\mathbb{Z}$,
$b,t\in\mathbb{N}$, and $1\le a+b\le a+tb\le N$, while the \textit{correlation
measure of order $\ell$ of $E_N$} is defined as
\[
C_{\ell}(E_N)=\max_{M,D} \left| \sum_{n=1}^{M} e_{n+d_1}
\cdots e_{n+d_{\ell}} \right|,
\]
where the maximum is taken over all $D=(d_1,\dots,d_{\ell})$ and $M$ such that
$0\le d_1<\dots <d_{\ell}<M+d_{\ell}\le N$.
\end{dfn}

\bigskip However, in many practical situations, a few ``good'' sequences are insufficient; instead, there is a need for large families $\mathcal{F}$ of ``good'' pseudorandom binary sequences. A fundamental requirement for these families is that their members must be ``independent'' of each other, and the family as a whole must exhibit a complex structure.
To address these needs, in \cite{Gycrossi} we introduced the \textbf{cross-correlation measure of order $\ell$}, denoted by $\Phi_\ell(\mathcal{F})$. It is an advanced characteristic of the family. While the correlation measure $C_\ell(E_N)$ compares different elements of a single sequence (\textit{autocorrelation type}), the cross-correlation measure compares elements of \textit{different sequences} within the family (\textit{cross-correlation type}).

\begin{dfn}\label{dfn02}
Let $\mathcal{F}$ be a family of binary sequences of length $N$. The sequences are of the form $E_N = (e_1, \dots, e_N)$, where $e_i \in \{-1, +1\}$. Let $\ell \in \mathbb{N}$ be the order.

\begin{enumerate}
    \item \textbf{Cross-Correlation Sum:} Consider $\ell$ sequences from the family: $E_N^{(1)}, \dots, E_N^{(\ell)} \in \mathcal{F}$. For a length $M \in \mathbb{N}$ and an $\ell$-tuple of non-negative integers $D = (d_1, \dots, d_\ell)$, where $0 \le d_1 \le \cdots \le d_\ell < M+d_\ell \le N$, the cross-correlation sum is defined as:
    \[V_\ell(E_N^{(1)}, \dots, E_N^{(\ell)}, M, D) = \sum_{n=1}^{M} e_{n+d_1}^{(1)} \cdots e_{n+d_\ell}^{(\ell)}.\]
    
    \item \textbf{Maximum Cross-Correlation:} The maximum of the absolute value of the sum, over all possible choices of $M$ and $D$, under the condition that if $E_N^{(i)} = E_N^{(j)}$ for some $i \ne j$, then $d_i \ne d_j$, is defined as:
    \[\tilde{C}_\ell(E_N^{(1)}, \dots, E_N^{(\ell)}) = \max_{M, D} \left| V_\ell(E_N^{(1)}, \dots, E_N^{(\ell)}, M, D) \right|.\]

  \item \textbf{Cross-Correlation Measure ($\Phi_\ell(\mathcal{F})$):}
    The cross-correlation measure of order $\ell$ of the family is the maximum of the maximum cross-correlation over all possible choices of $\ell$-tuples of sequences within the family:
    \[\Phi_\ell(\mathcal{F}) = \max_{E_N^{(1)}, \dots, E_N^{(\ell)} \in \mathcal{F}} \tilde{C}_\ell(E_N^{(1)}, \dots, E_N^{(\ell)}).\]
\end{enumerate}
\end{dfn}

\bigskip
This new measure $\Phi_\ell(\mathcal{F})$ is of significant theoretical interest:

\begin{itemize}
\item[] Guaranteeing a Bounded Correlation Measure: An upper bound for $\Phi_\ell(\mathcal{F})$ simultaneously provides an upper bound for the correlation measure $C_\ell(E_N)$ of every individual sequence in the family. Thus, estimating $\Phi_\ell(\mathcal{F})$ is sufficient to verify that the correlation measure of order $\ell$ is well-controlled for each individual sequence forming the family.
\item[] Characterizing Family Structure: As background motivation, we note that the cross-correlation measure was originally introduced to mathematically capture complex structural dependencies that are conceptually related to the \textit{strict avalanche property} and \textit{collision-freeness} (these notions appear, e.g., in \cite{G10}, \cite{G33}, \cite{G65}, \cite{G95}, \cite{G129}, \cite{G130}). For instance, a small value for the cross-correlation measure of order $2$ ($\Phi_2(\mathcal{F})=o(N)$) guarantees that the sequences are ``far apart'' from each other, demonstrating the sufficient complexity of the family structure. It should be noted, however, that while $\Phi_2(\mathcal{F})$ has a direct operational interpretation in communication systems (such as controlling multi-user interference in CDMA), for $\ell > 2$ the measure $\Phi_\ell(\mathcal{F})$ primarily detects higher-order statistical dependencies. Our quantitative approach focuses on the combinatorial and statistical pseudorandomness of finite sequences. Thus, while satisfying these strict mathematical measures is a fundamental requirement, we do not claim that a small higher-order correlation automatically guarantees full cryptographic security against practical operational attacks.
\end{itemize}
\bigskip 

The ``typical value'' of the cross-correlation measure was studied by M\'erai in \cite{Meraitypical}, where he proved that for almost all families with $|\mathcal{F}| < 2^{N/12}$ we have
\[
  \Phi_\ell (\mathcal{F}) \asymp \sqrt{N \left( \log \binom{N}{\ell} + \ell\log|\mathcal{F}| \right)}
\]
if $2 \le \ell \le N/(6\log_2 |\mathcal{F}|)$.

\bigskip
The construction of optimal families in this sense is a major challenge in the theory of pseudorandomness, as it is difficult to satisfy the threefold requirement of large family size, a small individual correlation measure of order $\ell$, and complex family structure simultaneously with a small cross-correlation measure. Recently, a number of authors have given constructions achieving a sublinear cross-correlation measure $\Phi_\ell(\mathcal{F})=o(N)$; see, e.g., \cite{Gyarirred}, \cite{Liuk}, \cite{Merai}, \cite{Winterhof}, and \cite{Yayla}.
The estimation of the cross-correlation measure of these families often relies on advanced tools from number theory, such as characters and Weil's theorem. Building upon this background, the present paper introduces a new, large family of binary sequences. We prove that this family possesses an order-optimal (up to logarithmic factors) cross-correlation measure, where the estimation is directly dependent on Corollary~\ref{cor02}, which, in turn, is a generalization of the famous Mason--Stothers theorem. Furthermore, the sequences within the family are given by an explicit polynomial construction, and the technical conditions requiring verification are negligible. 

The large family of sequences introduced here is based on the following construction by Mauduit, Rivat, and S\'ark\"ozy \cite{MRS}:

\bigskip
Let $p$ be an odd prime and $f(x) \in \mathbb{F}_p[x]$ be a polynomial, and define $E_p = (e_1, \dots, e_p)$ by
\begin{equation}\label{cs1}
e_n=\left\{
\begin{array}{ll}
    +1, & \textup{if } 0 \le r_p(f(n)) < p/2, \\
    -1, & \textup{if } p/2 < r_p(f(n)) < p,
\end{array}
\right.
\end{equation}
where $r_p(n)$ denotes the unique element $r \in \{0, \dots, p-1\}$ such that $n \equiv r \pmod p$.
Mauduit, Rivat, and S\'ark\"ozy proved that if the degree of the polynomial $f(x)$ is greater than $1$, the well-distribution measure $W$ and the correlation measure $C_{\ell}$ (where $2 \le \ell < \deg f - 1$) admit strong upper bounds.
A key question is whether this construction performs equally well when dealing with the cross-correlation measure. In the following, let $\ell$ denote the order of the cross-correlation measure.
We restrict our study to the sequences $E_p$  where the polynomial $f(x)$ in \eqref{cs1} is of the form
\[
f(x) = q(x)^k,
\]
where $k$ is fixed with  
\[
\ell (\ell-1) <k,
\]
and the polynomial $q(x)$ is of the form
\[
q(x) = x^r + a_{r-2}x^{r-2} + a_{r-3}x^{r-3} + \dots + a_1x + a_0
\]
(i.e., the coefficient of the $x^{r-1}$ term is $0$; in particular, for $r=1$ this means that the constant term must be zero, so the only admissible polynomial of degree one is $q(x)=x$), and the degree of the polynomial $q(x)$ satisfies
\[
1 \le \deg q < \frac{p}{k}.
\]

Thus, let $2\le d\le\frac{p}{k}$ and
\[
P_d=\{q(x) : q(x) = x^r + a_{r-2}x^{r-2} + \dots + a_1x + a_0\in\mathbb{F}_p[x],\ 1 \le \deg q < d \},
\]
and define
\begin{equation}\label{cs2}
\mathcal{F}_d = \{ E_p(q^k) : q \in P_d \},
\end{equation}
where the sequence $E_p(q^k) = (e_1,e_2,\dots,e_{p})$ is defined by the formula
\begin{equation*}
e_n=\left\{
\begin{array}{ll}
    +1, & \textup{if } 0 \le r_p(q(n)^k) < p/2, \\
    -1, & \textup{if } p/2 < r_p(q(n)^k) < p.
\end{array}
\right.
\end{equation*}

\begin{thm}\label{thm05}
  If $k, d\ge 2,$ and $\ell \ge 2$ are  integers with $\ell (\ell-1) < k \le \frac{p}{d}$ and the family $\mathcal{F}_d$ is defined by \eqref{cs2}, then for the cross-correlation measure of order $\ell$ we have
\[ \Phi_{\ell}(\mathcal{F}_d) < 5^{\ell+1} d k p^{1/2} (\log p)^{\ell+1}. \]
\end{thm}  

This construction provides a large family of binary sequences $\mathcal{F}_d$ that possesses strong theoretical properties, offering both a highly complex family structure and a tightly controlled individual correlation measure of order $\ell$. Crucially, the estimation of the cross-correlation measure of order $\ell$, $\Phi_{\ell}(\mathcal{F}_d),$ presented in Theorem~\ref{thm05} relies on the results on polynomial Diophantine equations (Corollary~\ref{cor02}), while the sequences themselves are given by an explicit polynomial construction, eliminating the need for substantial effort in verifying technical conditions.

Theorem~\ref{thm05} provides an upper bound for
$\Phi_{\ell}(\mathcal F_{d})$, namely 
$$\Phi_{\ell}(\mathcal{F}_{d}) \ll p^{1/2} (\log p)^{\ell+1},$$ 
where the implied constant depends only on $d,$ $k$, and $\ell$. 
This upper bound is sharp up to a logarithmic factor, since for any element $E_p$ in $\mathcal{F}_d$, we have $\Phi_{\ell}(\mathcal{F}_d) \ge C_{\ell}(E_p)$. 
According to Theorem 1.1 of \cite{Alon}, for even $\ell$, 
$$C_{\ell}(E_p) \gg \sqrt{p}$$ 
holds for any sequence $E_p$. 
If $\ell$ is odd, then for sufficiently large $p$, by the inequalities 
$$C_{2}(E_p) \le \Phi_{2}(\mathcal{F}_d) < 5^{2+1} d k p^{1/2}
(\log p)^{2+1} < \frac{p^{2/3}}{25\sqrt{\log p}},$$ 
Corollary 1 of \cite{C2C3} guarantees that $C_{\ell}(E_p) \gg \sqrt{p}$ holds for odd $\ell$ as well.
Consequently,
$$\sqrt{p} \ll C_{\ell}(E_p) \le \Phi_{\ell}(\mathcal{F}_d). $$ 
Hence, the upper bound given in Theorem~\ref{thm05} is indeed sharp up to a logarithmic factor.
Another interesting and important question is determining the size of the set $\mathcal{F}_d$.
\begin{thm}\lb{thmfd} If $d \ge 2$ and $k > 2$ are integers with $d k < \frac{p^{1/2}}{125 (\log p)^3}$, then
$$|\mathcal{F}_d| = |P_d| = \frac{p^{d-1} - 1}{p - 1}.$$
\end{thm}

%%%%%%%%%%%%%%%%%%%%%%%%%%%%%%%%%%%%
% ABC-tétel polinomkra bizonyítása %
%%%%%%%%%%%%%%%%%%%%%%%%%%%%%%%%%%%%

\section{Proofs}

\noindent\textbf{Proof of Theorem~\ref{thm04}.}
Let $F$ be either the field $\mathbb{C}$ or $\overline{\mathbb{F}_p}$. Consider the polynomials $f_1, f_2, \dots, f_m \in F[t]$ such that $\sum_{i=1}^m f_i = 0$. First, we consider the case where any $m-1$ of the polynomials $f_1, f_2, \dots, f_m$ are linearly independent. Let $d_i = \deg(f_i)$. Without loss of generality, assume $d_1 \ge d_2 \ge \dots \ge d_m$.

Define the Wronskian determinant $D$ for the polynomials $f_2, f_3, \dots, f_m$:
\begin{equation}
D = \det \begin{pmatrix} 
f_2 & f_3 & \cdots & f_{m} \\ 
f_2' & f_3' & \cdots & f_{m}' \\ 
\vdots & \vdots & \ddots & \vdots \\ 
f_2^{(m-2)} & f_3^{(m-2)} & \cdots & f_{m}^{(m-2)} 
\end{pmatrix}.\label{Wr5}
\end{equation}

First, we will prove that this determinant is non-zero.
If $F = \mathbb{C}$, it is well known that the Wronskian of analytic functions is $0$ if and only if they are linearly dependent (see, e.g., \cite[pp. 91--92]{Boc1}, \cite[Theorem II]{Boc2}, \cite[Chap. 3, \S 7]{Hur}, and \cite[Theorem 3]{Kru}). This property fails in fields of positive characteristic. (For instance, consider the polynomials $t^p$ and $1$ in characteristic $p$, where their Wronskian is identically zero, yet they are linearly independent.) However, we also wish to prove this for the case where $F = \overline{\mathbb{F}_p}$ and the degrees of the polynomials are less than $p$. We will now prove the following:

\begin{lem}[Wronskian over Positive Characteristic]\label{lem01}
Let $F$ be a field of characteristic $p>0$, and let $f_1, \dots, f_m \in F[t]$ be polynomials.
If the degrees of the polynomials satisfy
\[ \deg(f_i) < p \quad \text{for all } i\in\{1,2,\dots,m\}, \]
then the Wronskian criterion holds:
\[ W(f_1, \dots, f_m) = 0 \iff f_1, \dots, f_m \text{ are linearly dependent.} \]
\end{lem}

\noindent\textbf{Proof of Lemma~\ref{lem01}.}
One direction is trivial: if the polynomials $f_1, \dots, f_m$ are linearly dependent, then the Wronskian is zero. This follows from the fact that if
\[ \lambda_1 f_1 + \cdots + \lambda_m f_m = 0 \]
holds (for some constants $\lambda_i$ not all zero), then differentiating this relation yields
\[ \lambda_1 f_1^{(i)} + \cdots + \lambda_m f_m^{(i)} = 0 \]
for all derivatives of order $i$. This implies that the columns of the Wronskian matrix are linearly dependent, and thus its determinant is indeed zero.

The other direction is more involved:
Suppose that $f_1, \dots, f_m$ are linearly independent and $\deg(f_i) < p$. We will prove that $W(f_1, \dots, f_m)$ is non-zero.

Due to the linear independence of the polynomials $\{f_i\}$, there exists a basis $\{g_j\}$ of $\textup{span}(f_1, \dots, f_m)$ (consisting of polynomials over $F$) obtainable by linear combinations of the $\{f_i\}$, such that $\deg(g_j) = d_j$ and the degrees are strictly monotonically decreasing: $d_1 > d_2 > \dots > d_m$. This is possible because if two polynomials have the same degree, one can replace one of them with an appropriate linear combination to cancel the leading term, resulting in a polynomial of a smaller degree. In this case, $W(g_1, \dots, g_m) = c \cdot W(f_1, \dots, f_m)$, where $c \ne 0$.

The Wronskian matrix of the polynomials $g_j$ is given by:
\[ M = (g_j^{(i-1)})_{i,j=1}^m. \]

So we may assume $p>d_1>d_2>\dots>d_m\ge 0$.
The Wronskian $W(g_1, \dots, g_m)$ is a polynomial in $t$ whose degree is at most:
\[ D_{\text{deg}} = \sum_{j=1}^m (d_j - (j-1)). \]
The coefficient of the term of degree $D_{\text{deg}}$ can be calculated using a Vandermonde-like determinant, namely, by replacing every entry $g_j^{(i-1)}$ of the original polynomial matrix with the coefficient of $t^{d_j-(i-1)}$ in $g_j^{(i-1)}$. If $r_j$ is the leading coefficient of $g_j$, this value is $d_j(d_j-1)\dots (d_j-(i-2))r_j$ if $m\ge i \ge 2$, and $r_j$ if $i=1$. Thus, the coefficient of the term of degree $D_{\text{deg}}$ is the determinant of the following matrix multiplied by $r_1r_2\dots r_m$:
\[
R= \begin{pmatrix}
1 & 1 & \cdots & 1 \\
d_1 & d_2 & \cdots & d_m \\
d_1(d_1-1) & d_2(d_2-1) & \cdots & d_m(d_m-1) \\
\vdots & \vdots & \ddots & \vdots \\
d_1 \dots (d_1-m+2) & d_2 \dots (d_2-m+2) & \cdots & d_m \dots (d_m-m+2)
\end{pmatrix}.
\]
We would like to prove that the determinant of $R$ is non-zero.
The rows of the matrix $R$ correspond to the values of the falling factorial polynomials $P_k(x) = x(x-1)\dots(x-k+1)$ evaluated at the points $d_j$.
The $i$-th row (corresponding to $k=i-1$) contains the values $P_{i-1}(d_j)$.

Notice that every falling factorial polynomial $P_k(x)$ is a monic polynomial of degree $k$ in $x$, which can be written as a linear combination of the standard powers:
\[ P_{k}(x) = x^k + c_{k-1} x^{k-1} + \dots + c_1 x + c_0. \]
This means that the $(k+1)$-th row of the matrix $R$ (given by $P_k(d_j)$) is a linear combination of the $(k+1)$-th row of the standard Vandermonde matrix $V = (d_j^{i-1})_{i,j=1}^m$ and its preceding rows.

Since elementary row operations (adding a constant multiple of one row to another row) do not change the value of the determinant, the determinant of $R$ is equal to the determinant of the standard Vandermonde matrix:
\[ \det(R) = \det(V(d_1, \dots, d_m)). \] 
Since $p>d_1>d_2>\dots>d_m\ge 0$, the $d_j$ values are distinct in $F$, so we have 
\[ \det(R) = \det(V(d_1, \dots, d_m)) \ne 0, \]
meaning that $W(g_1, \dots, g_m)$ contains a non-zero term of degree $D_{\text{deg}}$. Hence, $W(g_1,\dots,g_m)$ and, consequently, $W(f_1,\dots,f_m)$ are non-zero. This completes the proof of the lemma.

\bigskip
Next, we proceed to the proof of Theorem~\ref{thm04}.
By our assumption for this special case, any $m-1$ of the polynomials are linearly independent. In particular, $f_2, \dots, f_m$ are linearly independent, so the Wronskian determinant $D$ given in \eqref{Wr5} is non-zero ($D \neq 0$). The degree of $D$ can be bounded from above by considering the degrees of the terms in the expansion:
\begin{equation*}
\deg(D) \le \sum_{j=2}^{m} \deg(f_j^{(j-2)}) \le \sum_{j=2}^{m} (d_j - (j-2)) = \sum_{j=2}^{m} d_j - \frac{(m-1)(m-2)}{2}.
\end{equation*}

Let $g_i = \gcd(f_i, f_i', \dots, f_i^{(m-2)})$.
We will prove that
\[ \deg(g_i) \ge d_i - (m-2)r(f_i). \]
To this end, let us write $f_i$ in the form 
\[ f_i = c_i(t-\alpha_1)^{e_1} \cdots (t-\alpha_{r(f_i)})^{e_{r(f_i)}}, \]
where $c_i \in F \setminus \{0\}$. Then, in the factorizations of $f_i, f_i', \dots, f_i^{(m-2)}$, the exponent of $t-\alpha_k$ is at least $\max(0, e_k - (m-2)) \ge$ $e_k - (m-2)$. Since this holds for all $1 \le k \le r(f_i)$, we obtain that $\deg(g_i) \ge d_i - (m-2)r(f_i)$.

Since each column in $D$ corresponding to $f_j$ is divisible by $g_j$, we have $\prod_{j=2}^{m} g_j \mid D$. 
Due to the relation $-f_1 = \sum_{j=2}^m f_j$, we can replace the column of $f_k$ in $D$ with a column of $-f_1$ and its derivatives by adding all other columns to it. The properties of determinants ensure that this operation results in $\pm D$. Consequently, the product of any $m-1$ of the polynomials $g_i$ divides $D$.

We prove that $\prod_{i=1}^{m} g_i$ also divides $D$. To this end, let us consider a linear factor $(t-\alpha)$ of $\prod_{i=1}^{m} g_i$. Since the polynomials $f_i$ are collectively relatively prime, there exists an index $h$ such that $(t-\alpha) \nmid f_h$. Then $(t-\alpha) \nmid g_h$. This implies that the exponent of $(t-\alpha)$ in $\prod_{i=1}^{m} g_i$ is the same as in $\prod_{i=1, i \ne h}^{m} g_i$. Since $\prod_{i=1, i \ne h}^{m} g_i$ divides $D$, the exponent of $(t-\alpha)$ in $D$ is at least as large as its exponent in $\prod_{i=1}^{m} g_i$. This holds for every linear factor $(t-\alpha)$ of $\prod_{i=1}^{m} g_i$, and thus $\prod_{i=1}^{m} g_i$ indeed divides $D$:
\begin{equation*}
\prod_{i=1}^{m} g_i \mid D.
\end{equation*}

The divisibility relation implies the following degree inequality:
\begin{equation*}
\deg(D) \ge \sum_{i=1}^{m} \deg(g_i) \ge \sum_{i=1}^{m} (d_i - (m-2)r(f_i)).
\end{equation*}
Comparing the lower bound with the upper bound yields:
\begin{equation*}
\sum_{i=1}^{m} d_i - (m-2)\sum_{i=1}^{m} r(f_i) \le \sum_{j=2}^{m} d_j - \frac{(m-1)(m-2)}{2}.
\end{equation*}
Thus,
\begin{equation*}
\deg(f_1) = d_1 \le (m-2) \sum_{j=1}^{m} r(f_j) - \frac{(m-2)(m-1)}{2}.
\end{equation*}

Thus, we have proved the theorem in the special case where any $m-1$ of the polynomials $f_i$ are linearly independent. For the general case, we will need the following lemma:

\begin{lem}\label{lem02}
Let $w \ge 2$ be an integer and $S$ be a real number such that $S \ge w-1$. Then
\begin{equation*}
(w-2)S - \frac{(w-2)(w-1)}{2} \le (w-1)S - \frac{(w-1)w}{2}.
\end{equation*}
\end{lem}

\bigskip\noindent\textbf{Proof of Lemma~\ref{lem02}.}
Let us study the difference between the right-hand side and the left-hand side:
\begin{equation*}
\left( (w-1)S - \frac{(w-1)w}{2} \right) - \left( (w-2)S - \frac{(w-2)(w-1)}{2} \right) = S - (w-1).
\end{equation*}
Since by assumption $S \ge w-1$, this difference is non-negative, which completes the proof.

Next, consider the case where there exist $m-1$ linearly dependent polynomials. Let us take a vanishing linear combination that contains $f_1$ and has the minimal number of terms. Without loss of generality, we may assume that this linear combination is of the form
\begin{equation*}
\lambda_{1}f_{1}+\lambda_{2}f_{2}+\dots+\lambda_{w}f_{w}=0,
\end{equation*}
where $\lambda_{1}, \dots, \lambda_{w} \in F \setminus \{0\}$ and $\gcd (f_{1}, \dots, f_{w}) = 1$. (Note that $w \ge 3$, since at most one $f_i$ is constant.) We can apply the special case of the theorem proven above to these polynomials $\lambda_{1}f_{1}, \dots, \lambda_{w}f_{w}$, since any $w-1$ among them are linearly independent. Thus,
\begin{equation*}
\deg(f_{1}) \le \max_{1 \le i \le w} \deg(f_{i}) \le (w-2) \sum_{j=1}^{w} r(f_{j}) - \frac{(w-2)(w-1)}{2}.
\end{equation*}

Let $S = \sum_{j=1}^{w} r(f_{j})$. Since among the polynomials $f_1, \dots, f_w$ there is at most one constant, we have $S \ge w-1$. By applying Lemma~\ref{lem02}, we obtain:
\begin{equation*}
(w-2) \sum_{j=1}^{w} r(f_{j}) - \frac{(w-2)(w-1)}{2} \le (w-1) \sum_{j=1}^{w} r(f_{j}) - \frac{(w-1)w}{2}.
\end{equation*}

Furthermore, since $r(f_{w+1}) \ge 0$, replacing the sum up to $w$ with the sum up to $w+1$ can only increase the right-hand side:
\begin{equation*}
(w-1) \sum_{j=1}^{w} r(f_{j}) - \frac{(w-1)w}{2} \le (w-1) \sum_{j=1}^{w+1} r(f_{j}) - \frac{(w-1)w}{2}.
\end{equation*}

By iterating this process step by step from $w$ up to $m$, we preserve the upper bound and finally obtain:
\begin{equation*}
\max_{1 \le i \le m} \deg(f_{i}) = \deg(f_{1}) \le (m-2) \sum_{j=1}^{m} r(f_{j}) - \frac{(m-2)(m-1)}{2},
\end{equation*}
which completes the proof of Theorem~\ref{thm04}.

\bigskip\noindent\textbf{Proof of Corollary~\ref{cor01}.}
Consider a vanishing linear combination of the polynomials $p_1^k, p_2^k, \dots, p_m^k$ of minimal length.

By the assumption of Corollary~\ref{cor01}, such a linear combination exists; let it be
\[
\mu_1 p_{i_1}^k + \mu_2 p_{i_2}^k + \dots + \mu_s p_{i_s}^k = 0,
\]
where $\mu_1, \dots, \mu_s \in F \setminus \{0\}$. Let $d = \gcd(p_{i_1}, \dots, p_{i_s})$ and
  $f_j = \mu_j (p_{i_j}/d)^k$ for $j=1, \dots, s$. Then
\[
  f_1+f_2+\dots+f_s=0.
\]
If $s=1$, the equation reduces to $\mu_1 p_{i_1}^k = 0$, which is impossible since $p_{i_1} \ne 0$. If $s=2$, the equation $\mu_1 p_{i_1}^k + \mu_2 p_{i_2}^k = 0$ implies $(p_{i_1}/p_{i_2})^k = -\mu_2/\mu_1$, meaning that $p_{i_1}$ is a constant multiple of $p_{i_2}$, which contradicts our assumptions. Thus, we may assume $s \ge 3$.

Then, at most one of the polynomials $f_1, \dots, f_s$ is constant; otherwise, at least two of $p_{i_1}, \dots, p_{i_s}$ would be constant multiples of $d$ {and hence of each other, which is impossible by the assumption of Corollary~\ref{cor01}.
  Thus, the conditions of Theorem~\ref{thm04} are satisfied for the polynomials $f_1, \dots, f_s$, since they admit no shorter vanishing linear combination,
and $\gcd(f_1, \dots, f_s) = 1$. By Theorem~\ref{thm04}, for each $j=1,\dots,s$, we have $k\deg(p_{i_j}/d) \le (s-2)\sum_{\nu=1}^s \deg(p_{i_\nu}/d) - \frac{(s-2)(s-1)}{2}$; summing over $j=1,\dots,s$ yields
\[
k < s(s-2) \le m(m-2),
\]
and hence
\[
k \le m(m-2) - 1.
\]

\bigskip\noindent\textbf{Proof of Corollary~\ref{cor02}.}
If $m=1$, the statement is trivial; so assume that $m \ge 2$ and  
\begin{equation*}
\lambda_1 p_1^k + \dots + \lambda_m p_m^k - (c_1t+c_0) = 0.
\end{equation*}
Let us take a linear combination of the polynomials $p_1^k, \dots, p_m^k, c_1t+c_0$ that equals $0$ and has the minimal number of terms.
If it is of the form
\begin{equation*}
\alpha_1 p_{i_1}^k + \alpha_2 p_{i_2}^k + \dots + \alpha_s p_{i_s}^k = 0,
\end{equation*}
then, by Corollary~\ref{cor01}, $k < s(s-2) \le m(m-2) < m(m-1)$ indeed holds.

If this linear combination is of the form
\begin{equation}
\alpha_1 p_{i_1}^k + \dots + \alpha_s p_{i_s}^k + \alpha_{s+1}(c_1t+c_0) = 0,\lb{l01}
\end{equation}
where $\alpha_1, \dots, \alpha_{s+1} \in F \setminus \{0\}$ and $c_1t+c_0 \ne 0$, then we distinguish two cases. Note that since $c_1t+c_0$ has degree $\le 1$, $s=1$ would imply that $\alpha_1 p_{i_1}^k$ has degree $\le 1$, meaning $k=1$. For $m \ge 2$, the inequality $k=1 \le m(m-1)$ is trivially true (with strict inequality for $m \ge 2$). Thus, we may assume $s \ge 2$.

\bigskip
\noindent\textbf{Case I:} $\gcd(p_{i_1}, \dots, p_{i_s}, c_1t+c_0) = 1$. We apply Theorem~\ref{thm04} to the $M = s+1$ polynomials $\alpha_j p_{i_j}^k$ ($j=1, \dots, s$) and $\alpha_{s+1}(c_1t+c_0)$. Since $M=s+1$, the subtracted term is $\frac{(M-1)(M-2)}{2} = \frac{s(s-1)}{2}$. Thus:
\begin{align*}
k \deg(p_{i_j}) &\le (s-1) \left( \sum_{\mu=1}^s  r(p_{i_{\mu}}^k) + 1 \right) - \frac{s(s-1)}{2}\\
&\le (s-1) \left( \sum_{\mu=1}^s \deg(p_{i_{\mu}}) + 1 \right) - \frac{s(s-1)}{2}.  
\end{align*}  
Summing over $j=1, \dots, s$:
\begin{align*} 
k \sum_{j=1}^s \deg(p_{i_j}) &\le s(s-1) \sum_{\mu=1}^s \deg(p_{i_{\mu}}) + s(s-1) - \frac{s^2(s-1)}{2} \\
&= s(s-1) \sum_{j=1}^s \deg(p_{i_j}) + \frac{s(s-1)(2-s)}{2}. 
\end{align*}
Since $s \ge 2$, the term $\frac{s(s-1)(2-s)}{2} \le 0$. Thus, $k \le s(s-1) \le m(m-1)$. Equality can only hold if $2-s=0$ and $s=m$, meaning $m=2$. 

\bigskip
\noindent\textbf{Case II:} $\gcd(p_{i_1}, \dots, p_{i_s}, c_1t+c_0) = c_1t+c_0$, where $c_1 \neq 0$. Assume that $k \ge s(s-1)$ (otherwise $k < s(s-1) \le m(m-1)$ holds immediately). Let $p_{i_j} = (c_1t+c_0)h_{i_j}$ for $j = 1, \dots, s$. Dividing \eqref{l01} by $c_1t+c_0$ gives:
\begin{equation*}
\alpha_1(c_1t+c_0)^{k-1}h_{i_1}^k + \dots + \alpha_s(c_1t+c_0)^{k-1}h_{i_s}^k + \alpha_{s+1} = 0.
\end{equation*}

We apply Theorem~\ref{thm04} to the $M = s+1$ polynomials $\alpha_j(c_1t+c_0)^{k-1}h_{i_j}^k$ ($j \le s$) and $\alpha_{s+1}$. Notice that $\alpha_{s+1}$ is a nonzero constant, so its number of distinct roots is $0$.
\begin{align*}
k-1 + k \deg(h_{i_j}) &\le (s-1)\left(\sum_{\mu=1}^{s}  r( (c_1t+c_0)h_{i_{\mu}}) + 0 \right) - \frac{s(s-1)}{2}\\
&\le (s-1)\left(\sum_{\mu=1}^{s} (1 + \deg(h_{i_{\mu}}))\right) - \frac{s(s-1)}{2}\\
&= (s-1)\sum_{\mu=1}^{s} \deg(h_{i_{\mu}}) + s(s-1) - \frac{s(s-1)}{2}\\
&= (s-1)\sum_{\mu=1}^{s} \deg(h_{i_{\mu}}) + \frac{s(s-1)}{2}.
\end{align*}                               
Summing this over $j=1, \dots, s$:
\begin{align}
s(k-1) + k \sum_{j=1}^s \deg(h_{i_j}) &\le s(s-1) \sum_{j=1}^s \deg(h_{i_j}) + \frac{s^2(s-1)}{2}\notag \\
k\sum_{j=1}^s \deg(h_{i_j}) &\le s(s-1) \sum_{j=1}^s \deg(h_{i_j}) + \frac{s^2(s-1)}{2} - s(k-1).\lb{wixi}
\end{align}
If $k > s(s-1)$, then since $k$ is an integer, we have $k-1 \ge s(s-1)$. Substituting this into the constant term, we get:
\begin{equation*}
\frac{s^2(s-1)}{2} - s(k-1) \le \frac{s^2(s-1)}{2} - s(s(s-1)) = -\frac{s^2(s-1)}{2}.
\end{equation*}
Since $s \ge 2$, this term is strictly negative. Thus, noting that $\sum_{j=1}^s \deg(h_{i_j}) \ge s-1 > 0$ (as at most one $h_{i_j}$ is constant):
\begin{equation*}
k \sum_{j=1}^s \deg(h_{i_j}) < s(s-1) \sum_{j=1}^s \deg(h_{i_j}).
\end{equation*}
This implies $k < s(s-1)$, contradicting $k > s(s-1)$. Thus, in this case as well, $k \le s(s-1) \le m(m-1)$.
Let us also study when equality holds, that is,
\begin{equation}
k=s(s-1)=m(m-1).\lb{wix00}
\end{equation}
Then, by \eqref{wixi},
\begin{align}
s(s-1)\sum_{j=1}^{s}\deg (h_{i_j})
&\le s(s-1)\sum_{j=1}^{s}\deg (h_{i_j}) + \frac{s^2(s-1)}{2}-s(s(s-1)-1)\notag \\
&= s(s-1)\sum_{j=1}^{s}\deg (h_{i_j}) -\dfrac{s}{2}\zj{s^2-s-2}.\lb{wix01}
\end{align}
However, if $s\ge 3$, then $s^2-s-2>0$, in which case
\eqref{wix01} cannot hold. Thus, we must have $s=2$, and then, by
\eqref{wix00}, $k=m=2$.

\bigskip
\noindent\textbf{Remark:} The bound $k \le m(m-1)$ in Corollary~\ref{cor02} is sharp for $m=2$. For instance, setting $p_1 = t+1$, $p_2 = t$, $\lambda_1 = 1$, and $\lambda_2 = -1$ yields $(t+1)^2 - t^2 = 2t+1$. In this case, $k=2$, which exactly matches the upper bound $m(m-1) = 2 \cdot 1 = 2$, while the resulting polynomial has degree $1$.

%%%%%%%%%%%%%%%%%%%%%%%%%%%%%%%%%%
% Kriptográfiai rész bizonyítása %
%%%%%%%%%%%%%%%%%%%%%%%%%%%%%%%%%%

\bigskip\noindent\textbf{Proof of Theorem~\ref{thm05}.}
  Let $M \in \mathbb{N}$ and $D = (d_1, \dots, d_\ell)$, where
\begin{equation*}
    0 \le d_1 \le d_2 \le \cdots \le d_\ell < M+d_\ell \le p,
\end{equation*}
and let $E_p^{(1)}, \dots, E_p^{(\ell)} \in \mathcal{F}_d$, subject to the condition that if $E_p^{(i)} = E_p^{(j)}$ for some $i \ne j$, then $d_i \ne d_j$. We will prove that
\begin{equation}\label{cs3}
    \left|V_\ell(E_p^{(1)}, \dots, E_p^{(\ell)}, M, D)\right| = \left|\sum_{n=1}^M e_{n+d_1}^{(1)} \cdots e_{n+d_\ell}^{(\ell)}\right| < 5^{\ell+1} d k p^{1/2} (\log p)^{\ell+1}.
\end{equation}
From this, we immediately get $\Phi_{\ell} (\mathcal{F}_d) < 5^{\ell+1} d k p^{1/2}(\log p)^{\ell+1}$. Let us proceed with the proof of \eqref{cs3}.

\bigskip 
First, we write $e(\alpha) = \exp(2i\pi\alpha)$ and $e_p(a) = e(a/p)$.
In order to give an explicit formula for the elements of the sequence $E_p^{(i)}$, we will use the following lemma:

\begin{lem}\label{lem04}
  For $n \in \mathbb{Z}$ and $p$ an odd integer, we have
\[ \frac{1}{p}\sum_{|a|<p/2} \nu_p(a)e_p(an) = \begin{cases} +1 & \text{if } r_p(n) < p/2, \\ -1 & \text{otherwise}, \end{cases} \]
where $\nu_p(a)$ is a function with period $p$ such that
\begin{align*}
  \nu_p(0) &= 1,\\
  \nu_p(a) &= 1+i\frac{(-1)^a-\cos(\pi a/p)}{\sin(\pi a/p)} \quad \text{if } 1 \le |a| < p/2.
\end{align*}  
Furthermore, $\nu_p(a)$ satisfies
\begin{equation*}%\label{cs10}
  \nu_p(a) = \begin{cases} O(1) & \text{if } a \text{ is even}, \\ -\dfrac{2ip}{\pi a}+O(1) & \text{if } a \text{ is odd}. \end{cases}
\end{equation*}  
\end{lem}

\noindent\textbf{Proof of Lemma~\ref{lem04}.}
This is Lemma 2 in \cite{MRS}, where we add a brief calculation to show that the implicit constants in the $O(1)$ terms are strictly bounded by $2$. Using the half-angle identities $1-\cos x = 2\sin^2(x/2)$, $1+\cos x = 2\cos^2(x/2)$, and $\sin x = 2\sin(x/2)\cos(x/2)$, we can explicitly bound $\nu_p(a)$. 
For even $a$, we obtain $\nu_p(a) = 1 + i \tan\left(\frac{\pi a}{2p}\right)$. Since $1 \le |a| < p/2$, we have $\left|\frac{\pi a}{2p}\right| < \frac{\pi}{4}$, which implies $\left|\tan\left(\frac{\pi a}{2p}\right)\right| < 1$, yielding the strict bound $|\nu_p(a)| < \sqrt{2} < 2$. 
For odd $a$, the same identities yield $\nu_p(a) = 1 - i \cot\left(\frac{\pi a}{2p}\right)$. We can rewrite this by separating the main term: $\nu_p(a) = -\frac{2ip}{\pi a} + 1 + i\left(\frac{2p}{\pi a} - \cot\frac{\pi a}{2p}\right)$. For $x = \frac{\pi |a|}{2p} \in (0, \pi/4)$, the function $1/x - \cot x$ is strictly positive and attains its maximum at $\pi/4$, which is bounded by $4/\pi - 1 < 0.28$. Therefore, the absolute value of the error term in the odd case is bounded by $\sqrt{1 + 0.28^2} \approx 1.04 < 2$.

\bigskip 
Let the polynomial generating the sequence $E_p^{(i)}$ be $q_i \in P_d$. That is, for the elements of the sequence $E_p^{(i)} = (e_1^{(i)}, e_2^{(i)}, \dots, e_p^{(i)})$, the following holds:
\begin{equation*}
e_n^{(i)}=\left\{
\begin{array}{ll}
    +1, & \text{if } 0 \le r_p(q_i(n)^k) < p/2, \\
    -1, & \text{if } p/2 < r_p(q_i(n)^k) < p.
\end{array}
\right.
\end{equation*}
We only need to prove the inequality \eqref{cs3} if the following holds:

\bigskip\noindent\textbf{Condition 1.}
If $q_i = q_j$ for some $i \neq j$, then $d_i \ne d_j$.

\bigskip
For $M \le p$ and $0 \le d_1 \le \dots \le d_{\ell} \le p - M$, we have
\begin{align}\label{csuj}
\sum_{n \le M} &e_{n+d_1}^{(1)} \cdots e_{n+d_{\ell}}^{(\ell)} \notag\\
&= \frac{1}{p^{\ell}} \sum_{|a_1| < p/2} \dots \sum_{|a_\ell| < p/2} \nu_p(a_1) \cdots \nu_p(a_{\ell}) \sum_{n \le M} e_{p} \left( a_1 q_1^k(n + d_1) + \cdots + a_{\ell} q_{\ell}^k(n + d_{\ell}) \right).
\end{align}
Next, we use Weil's theorem:

\begin{lem}[Weil]\label{lem05}
  For any prime $p$, any polynomial $f \in \mathbb{F}_p[x]$ of degree $r$ with $2 \le r < p$, and any integers $M$ and $K$ with $1 \le K \le p$, we have
  \[ \left| \sum_{n=M+1}^{M+K}e_p(f(n)) \right|
    < (r-1) p^{1/2} \left( \frac{2}{\pi} \log p + 2 \right)
    < 4rp^{1/2}\log p.
  \] 
\end{lem}

\noindent\textbf{Proof of Lemma~\ref{lem05}.}
This follows from a theorem of Weil \cite{Weil} by using an inequality of Vinogradov as presented in Niederreiter \cite{Nied} and Tiet\"av\"ainen \cite{Tiet} (see also \cite[Lemma 2]{Banks}). However, we will need a nearly optimized constant in the upper bound; hence, for the sake of completeness, we include a proof of the lemma in the above form.

\bigskip Let $S(a) = \sum_{x=1}^{p} e_p(f(x) - ax)$ denote the complete exponential sum. By the standard Weil bound for complete sums (see, for instance, Lidl and Niederreiter \cite[Theorem 5.38]{lidl1997}), we have $|S(a)| \le (r-1)\sqrt{p}$ for all integers $a$.
    
Using the orthogonality of additive characters, we can express the incomplete sum in terms of the complete sums by applying a finite Fourier transform. We write:
    \[ 
     \sum_{n=M+1}^{M+K} e_p(f(n)) = \frac{1}{p} \sum_{a=0}^{p-1} S(a) \sum_{n=M+1}^{M+K} e_p(an). 
    \]
We separate the $a=0$ term from the rest. Applying the triangle inequality and our bound on $|S(a)|$, we obtain:
    \[ 
\left| \sum_{n=M+1}^{M+K} e_p(f(n)) \right| \le \frac{1}{p} |S(0)| K + \frac{1}{p} \sum_{a=1}^{p-1} |S(a)| \left| \sum_{n=M+1}^{M+K} e_p(an) \right|. 
    \]
Since $|S(0)| \le (r-1)\sqrt{p}$ and $K \le p$, the first term is bounded by $(r-1)p^{1/2}$. For the remaining terms, we sum the finite geometric progression for $a \neq 0$:
    \[ 
    \left| \sum_{n=M+1}^{M+K} e_p(an) \right| = \left| \frac{e_p(a(M+K)) - e_p(aM)}{e_p(a) - 1} \right| \le \frac{2}{|e_p(a) - 1|} = \frac{1}{\sin(\pi a / p)}. 
    \]
Thus, it remains to bound the trigonometric sum $\sum_{a=1}^{p-1} (\sin(\pi a / p))^{-1}$. We assume $p > 2$ (the bound holds trivially for $p=2$). By symmetry, we split the sum in half:
    \[ 
\sum_{a=1}^{p-1} \frac{1}{\sin(\pi a / p)} = 2 \sum_{a=1}^{(p-1)/2} \frac{1}{\sin(\pi a / p)}.
    \]
Using the elementary inequality $\frac{1}{\sin x} \le \frac{1}{x} + 1$ valid for $x \in (0, \pi/2]$, we substitute $x = \pi a / p$:
    \[ 
2 \sum_{a=1}^{(p-1)/2} \frac{1}{\sin(\pi a / p)} \le 2 \sum_{a=1}^{(p-1)/2} \left( \frac{p}{\pi a} + 1 \right) = \frac{2p}{\pi} \sum_{a=1}^{(p-1)/2} \frac{1}{a} + p - 1. 
    \]
It is a standard property of the harmonic series that $\sum_{a=1}^{k} \frac{1}{a} < \log k + \gamma + \frac{1}{2k}$, where $\gamma \approx 0.577$ is the Euler--Mascheroni constant. For $k = (p-1)/2 \ge 1$ (checking $p=3,5,7$ directly and using $\frac{1}{2k} \le 0.1$ for $p \ge 11$), we safely have:
    \[ 
\sum_{a=1}^{(p-1)/2} \frac{1}{a} < \log\left(\frac{p}{2}\right) + \gamma + \frac{1}{p-1} < \log p.
    \]
Therefore, we obtain the standard trigonometric bound:
    \[ 
\sum_{a=1}^{p-1} \frac{1}{\sin(\pi a / p)} < \frac{2p}{\pi} \log p + p. 
    \]
(A similar inequality with optimally tuned constants is discussed by Cochrane in \cite{cochrane1987}.) 
    
Inserting this bound back into our initial inequality gives:
    \[ 
\left| \sum_{n=M+1}^{M+K} e_p(f(n)) \right| < \frac{(r-1)\sqrt{p}}{p} \left( p + \frac{2p}{\pi} \log p + p \right) = (r-1) p^{1/2} \left( \frac{2}{\pi} \log p + 2 \right). 
    \]
This completes the proof of Lemma~\ref{lem05}.

\bigskip
If the polynomial $a_1 q_1^k(x + d_1) + \cdots + a_{\ell} q_\ell^k(x + d_{\ell})$ is of degree $\ge 2$ for any $(a_1, \dots, a_{\ell}) \ne (0, \dots, 0)$ in the sum in \eqref{csuj}, then (noting that its degree is at most $k(d-1) < kd \le p$) by Lemma~\ref{lem05}, we get
\[
  \left| \sum_{n \le M} e_{n+d_1}^{(1)} \cdots e_{n+d_{\ell}}^{(\ell)} \right|
  < \frac{1}{p^{\ell}} \left( \left( \sum_{|a| < p/2} |\nu_p(a)| \right)^{\ell} 4 dkp^{1/2} \log p + M \right).
\]
Thus, by Lemma~\ref{lem04} and explicitly bounding the sum of $|\nu_p(a)|$,
\begin{align*} 
  \left|\sum_{n=1}^M e_{n+d_1}^{(1)} \cdots e_{n+d_\ell}^{(\ell)}\right|
  &< 4 dkp^{1/2} \log p \left( \frac{2}{\pi} \log p + 4 \right)^\ell + \frac{M}{p^\ell}\\
  &< 5^{\ell+1} d k p^{1/2} (\log p)^{\ell+1},
\end{align*}
which was to be proved.

\bigskip 
We now deduce from Corollary~\ref{cor02} that the polynomial
\[ a_{1}q_{1}^{k}(x+d_{1}) + \cdots + a_{\ell}q_{\ell}^{k}(x+d_{\ell}) \]
has degree at least $2$.
To prove this, let $I$ be the set
\[
  I=\{i:\ a_i\ne 0\}.
\]
Let $s = |I|$; then $s \ge 1$. Clearly,
\[
  a_{1}q_{1}^{k}(x+d_{1}) + \cdots + a_{\ell}q_{\ell}^{k}(x+d_{\ell})
  = \sum_{i\in I} a_iq_i^k(x+d_i).
\]
If $s = 1$, then $\sum_{i\in I} a_iq_i^k(x+d_i)$ contains only one term,
so its degree is at least $k\ge 2$. If $s\ge 2$, then we can
use Corollary~\ref{cor02}.
In order to apply Corollary~\ref{cor02}, we must show that the ratio of any two of the polynomials $q_i(x+d_i)$, $q_j(x+d_j)$ (for $i \ne j$) is not constant. Contrary to this statement, suppose that $q_i(x+d_i)$ and $q_j(x+d_j)$ are constant multiples of each other. In this case, the degrees of $q_i$ and $q_j$ must be equal:
\[ r = \deg(q_i) = \deg(q_j). \]
Since the leading coefficient of both polynomials is $1$ (they are monic), their ratio can be constant only if this constant is $1$, meaning that the two polynomials are identical:
\begin{equation}\label{ccss}
  q_i(x+d_i) = q_j(x+d_j).
\end{equation}
We know that both $q_i$ and $q_j$ are monic polynomials where the coefficient of the $x^{r-1}$ term is $0$ in both cases. Thus, the coefficient of $x^{r-1}$ in $q_i(x+d_i)$ is $rd_i$, and the coefficient of $x^{r-1}$ in $q_j(x+d_j)$ is $rd_j$. Therefore, by \eqref{ccss}:
\[ rd_i = rd_j. \]
Since we are working over $\mathbb{F}_p$ and $1 \le r = \deg(q_i) < d \le p/k < p$, we have $r \not\equiv 0 \pmod p$. Thus, $r$ is invertible in $\mathbb{F}_p$, which implies $d_i = d_j$ and consequently $q_i = q_j$, contradicting Condition 1.
Thus, we indeed get that the ratio of any two of the polynomials $q_i(x + d_i)$ (for $i = 1, \dots, \ell$) is not constant.
Suppose that $\sum_{i\in I} a_iq_i^k(x+d_i)$ has degree at most $1$.
Applying Corollary~\ref{cor02} yields
\[
  k\le s(s-1)\le \ell(\ell-1),
\]
which contradicts the hypothesis $k>\ell(\ell-1)$. Thus,
we have shown that
\[
  a_{1}q_{1}^{k}(x+d_{1}) + \cdots + a_{\ell}q_{\ell}^{k}(x+d_{\ell})
  = \sum_{i\in I} a_iq_i^k(x+d_i)
\]
has degree at least $2$, from which \eqref{cs3} follows.
This completes the proof of the inequality
\[ \Phi_\ell(\mathcal{F}_d)  < 5^{\ell+1} d k p^{1/2} (\log p)^{\ell+1}.\]

\bigskip\noindent\textbf{Proof of Theorem~\ref{thmfd}.}
Gyarmati, Mauduit, and S\'ark\"ozy studied the Hamming distance of sequences in \cite{Gycrossi}.
\begin{dfn}
If $N\in\mathbb N$, $E_N= (e_1,\dots,e_N )\in\{-1,+1\}^N$, and 
$E_N'=(e_1',\dots,e_N')\in\{-1,+1\}^N$, then the \textup{Hamming distance}
$d( E_N,E_N')$ between $E_N$ and $E_N'$ is defined by 
\[
d(E_N,E_N')=\ab{\{n:\ 1\le n\le N,\ e_n\ne e_n'\}}.
\] 
\end{dfn}

They proved the following result in \cite[Proposition 2]{Gycrossi}:
\begin{lem}\lb{lemfd}
If $N\in\mathbb N$,  $\mc F\subset \{-1,+1\}^N$, and 
$E_N=(e_1,\dots,e_N)\in\mc F$,
$E_N'=(e_1',\dots,e_N')\in\mc F$ with $E_N\ne E_N'$,
then we have
\begin{equation}
\ab{d(E_N,E_N')-\frac{N}{2}}
\le \frac{1}{2}
\tilde{C}_2 (E_N,E_N')
\le\frac{1}{2} \Phi_2 (\mc F).
\lb{a11}
\end{equation}
\end{lem}
In our case, if $\mathcal{F} = \mathcal{F}_d$, by applying Lemma~\ref{lemfd} and using the bound on $\Phi_2(\mathcal{F}_d)$, for $q_1, q_2 \in P_d$ with $q_1 \neq q_2$, we have
$$\left| d(E_p(q_1^k), E_p(q_2^k)) - \frac{p}{2} \right| \le
\frac{1}{2} \Phi_2(\mc F_d)<\frac{5^{2+1}}{2} d k p^{1/2} (\log p)^{2+1}.$$
That is, if
$$\frac{p}{2} > \frac{5^{2+1}}{2} d k p^{1/2} (\log p)^{2+1},$$
meaning $d k < \frac{p^{1/2}}{125 (\log p)^3}$, then $d(E_p(q_1^k), E_p(q_2^k)) > 0$, and thus the elements $E_p(q_1^k)$ and $E_p(q_2^k)$ in $\mathcal{F}_d$ are distinct.
Hence,
$$|\mathcal{F}_d| = |P_d| = \frac{p^{d-1} - 1}{p - 1}.$$

\section{Conclusion}

In this paper, we established an explicit $m$-term generalization of the Mason--Stothers theorem over the algebraic closure of finite fields. By relaxing the strict pairwise coprimality requirement to a vanishing subsum condition, and by appropriately restricting the polynomial degrees, we preserved the classical structure of the Wronskian determinant in positive characteristic. This algebraic framework allowed us to derive explicit upper bounds on the exponent $k$ in polynomial power sum equations (Corollaries~\ref{cor01} and \ref{cor02}).

These algebraic results provided the essential foundation for our application to pseudorandom binary sequences. Specifically, relying on Corollary~\ref{cor02}, we introduced a new, large family of binary sequences and proved a square-root-type upper bound for its cross-correlation measure of order $\ell$ (Theorem~\ref{thm05}). Furthermore, by utilizing the cross-correlation bound for $\ell=2$, we rigorously established the exact cardinality of this sequence family (Theorem~\ref{thmfd}).

\section*{Acknowledgements}
The authors would like to thank the anonymous referees for their careful reading of the manuscript and their highly constructive comments, which significantly improved the quality and clarity of the paper.

\bigskip\noindent
\footnotesize{\textbf{Funding:}
Research supported by the Hungarian National Research Development and 
Innovation Fund K146387.}

\bigskip\noindent
\footnotesize{\textbf{Data Availability Statement:}
  All data generated or analyzed during this study are included in the present
  paper.}

\bigskip\noindent\footnotesize{\textbf{Conflict of Interest Statement:}
The authors declare that they have no conflict of interest.}

\bigskip\noindent\footnotesize{\textbf{Declaration of generative AI and AI-assisted technologies in the manuscript preparation process:}
During the preparation of this work, the authors used Gemini for language editing, clarifying phrasing, and structuring specific sections of the text. The authors reviewed and edited the output as needed and take full responsibility for the content of the published article.

\noindent
Katalin Gyarmati\\
E\"otv\"os Lor\'and University, Institute of Mathematics,\\
H-1117 Budapest, P\'azm\'any P\'eter st. 1/C, Hungary\\
\noindent E-mail address: \texttt{katalin.gyarmati@ttk.elte.hu}

\bigskip

\noindent
Imre Z. Ruzsa\\
HUN-REN Alfr\'ed R\'enyi Institute of Mathematics\\
H-1053 Budapest, Re\'altanoda utca 13--15, Hungary\\
\noindent E-mail address: \texttt{ruzsa.z.imre@renyi.hu}

\end{document}